\documentclass[11pt,a4paper]{article}

\usepackage{amsmath}
\usepackage{amsfonts}
\usepackage{amsthm}
\usepackage{amssymb}
\usepackage{enumitem}
\usepackage{graphicx}
\usepackage{mathrsfs}
\usepackage{xcolor}
\usepackage[hidelinks]{hyperref}
\usepackage{fullpage}
\usepackage{array}

\usepackage{pgfplots}
\usetikzlibrary{math,calc,arrows,shapes.misc,positioning}
\pgfplotsset{compat=1.16}

\usepackage{xpatch}
\tracingpatches
\xpatchcmd{\proof}{\itshape}{\bf}{}{}
\xpatchcmd{\example}{\itshape}{\bf}{}{}
\numberwithin{equation}{section}

\newtheorem{thm}{Theorem}[section]
\newtheorem{lemma}[thm]{Lemma}

\newtheorem{cor}[thm]{Corollary}

\theoremstyle{definition}
\newtheorem{rmk}[thm]{Remark}

\theoremstyle{remark}
\newtheorem{example}[thm]{Example}

\newcommand{\R}{{\mathbb R}}

\let\P\undefined
\DeclareMathOperator{\P}{\mathbb{P}}

\newcommand{\cF}{{\mathcal F}}

\newcommand{\cL}{{\mathcal L}}

\newcommand{\tchi}{{\tilde \chi}}

\newcommand{\eps}{\varepsilon}

\newcommand{\TV}{\mathrm{TV}}

\newcommand{\floor}[1]{\lfloor #1 \rfloor}

\newcommand{\bI}{\mathbf{I}}

 \usepackage{stmaryrd}

\usepackage{mathrsfs}

\title{Rates of memory loss for infinite measure preserving intermittent maps}

\author{
    Alexey Korepanov\thanks{
        School of Sciences, Great Bay University, Dongguan 523000, PR China.
        \url{khumarahn@gmail.com}
    }
    \and
    YuTong Wei\thanks{
        School of Mathematical Sciences, University of Science and Technology of China, Hefei 230026, PR China.
        \url{wytustc@mail.ustc.edu.cn}
    }
}

\date{8 December 2026}

\begin{document}

\maketitle

\begin{abstract}
    We estimate memory loss for the family of Liverani-Saussol-Vaienti (LSV)
    intermittent maps, including when the physical invariant measure is infinite.

    Memory loss is a basic measure of chaos: it describes decay of the distance between
    two initial probability measures, evolved by the dynamics, in total variation.

    Memory loss is known to occur in the abstract generality of nonsingular exact
    dynamical systems, and it has been carefully estimated for probability measure
    preserving systems. Yet, to the best of our knowledge, this is the first
    quantification of memory loss for infinite measure preserving systems,
    other than null recurrent Markov chains.

    Our results are specific to LSV maps and are conditional on rigorous numerics
    from Korepanov-Wei-Wormell'26. The proof is thus narrow and complicated,
    but it implements the only strategy we know to yield sharp and uniform rates
    at the boundary between the finite and infinite measure regimes.
\end{abstract}

\section{Introduction and result}

We consider the family of Liverani-Saussol-Vaienti~\cite{LSV99} intermittent maps
$T \colon [0,1] \to [0,1]$, with $\alpha > 0$ a parameter:
\[
    T(x) = \begin{cases}
        x ( 1 + 2^{1/\alpha} x^{1/\alpha}) ,& x \leq 1/2 \\
        2x - 1 ,& x > 1/2
    \end{cases}
    \qquad \qquad \qquad \qquad
    \begin{tikzpicture}[baseline=(current bounding box.center)]
        \tikzmath{ \GAMMA = 1.25; \FACTOR = 2^\GAMMA; }
        \begin{axis}[
            height       = 2in,
            xmax         = 1.05,
            ymax         = 1.05,
            xtick        = {0.0, 0.5, 1.0},
            xticklabels  = {$0$, $1/2$, $1$},
            axis x line  = bottom,
            ytick        = {0.0, 1.0},
            yticklabels  = {$0$, $1$},
            axis y line  = left,
            line cap=round
            ]
            % dashed lines
            \addplot[gray,dotted] coordinates { (0,1) (1,1) };
            \addplot[gray,dotted] coordinates { (1,0) (1,1) };
            \addplot[gray,dotted] coordinates { (0,0) (1,1) };
            \addplot[gray,dotted] coordinates { (0.5,0) (0.5,1) };
            % Graph of T
            \addplot[red,very thick,domain=0.0:0.5, samples=21]{ x * (1 + \FACTOR * x^\GAMMA) };
            \addplot[red,very thick,domain=0.5:1.0, samples=2]{ 2*x - 1 };
        \end{axis}
    \end{tikzpicture}
\]
The interest in this map comes from physics, the study of intermittent transitions
between turbulence and laminar flow in liquids~\cite{PM80}.
In dynamical systems, this is a prototype nonuniformly expanding
system, a standard testbed for new ideas.

For each value of the parameter, $T$ admits a unique (up to scaling) absolutely
continuous invariant measure with density $\sim x^{- 1 / \alpha}$ near $0$.
This measure is finite for $\alpha > 1$, and infinite otherwise.

We study \emph{memory loss}, perhaps the most natural probabilistic quantification
of chaos. Given two probability measures $\mu$ and $\nu$, how small is
$\| T_*^n \mu - T_*^n \nu \|_{\TV}$ for large $n$? Here $T_*$ is the pushforward operator,
and $\| \cdot \|_{\TV}$ is the total variation norm.

Memory loss has been carefully estimated in the finite measure case, $\alpha > 1$.
For measures with (bounded) H\"older continuous densities,
$\| T_*^n \mu - T_*^n \nu \|_{\TV} \lesssim n^{-\alpha}$, and for more general
class of measures including the invariant measure,
$\| T_*^n \mu - T_*^n \nu \|_{\TV} \lesssim n^{-\alpha + 1}$;
both rates are sharp~\cite{G04a}, see also~\cite{Y98,Y99,H04,KL21,AHNTV15}.

For infinite invariant measure, $\alpha \leq 1$, we are not aware of \emph{any} quantitative
bounds. We do know however that $\| T_*^n \mu - T_*^n \nu \|_{\TV} \to 0$ for every
two absolutely continuous probability measures $\mu, \nu$ and every $\alpha$,
as a corollary of that $T$ is nonsingular
and exact, see~\cite{L71} or~\cite[Theorem~1.3.3]{A97} for an abstract result,
and~\cite{T83,L16} for verification of exactness for $\alpha \leq 1$.

Our main result is:

\begin{thm}
    \label{thm:one}
    For all $\alpha \in [1-10^{-51}, 1+10^{-51}]$ and probability measures
    $\mu$, $\nu$ with $C^2$ densities on $[0,1]$,
    \[
        \| T_*^n \mu - T_*^n \nu \|_{\TV}
        \leq C \, \frac{\sum_{j=1}^n j^{-2\alpha}}{n^\alpha \sum_{j=1}^n j^{-\alpha}}
        ,
    \]
    where $C$ depends only on the $C^2$ norms of the densities (and not on $\alpha$ or $n$).
    Moreover, this rate is sharp: there exist probability measures $\mu$, $\nu$ with
    $C^\infty$ densities on $[0, 1]$ satisfying the reverse inequality for all $n \geq 1$.
\end{thm}

\begin{rmk}
    Our proof actually yields Theorem~\ref{thm:one} on any compact interval of $\alpha > 0$
    where the density of the invariant measure satisfies certain monotonicity condition,
    see~\eqref{eq:able-abel}.
    We have verified it for $\alpha \in [q - 10^{-51}, q + 10^{-51}]$
    for each $q \in \bigl\{ \frac{256}{1024}, \frac{257}{1024}, \ldots, \frac{1536}{1024} \bigr\}$,
    and we conjecture that it holds for all $\alpha > 0$.
    However, our verification uses complex rigorous numerics, which despite our best effort at optimization
    takes about a minute of CPU time for each small interval, and we were not able to check all $\alpha$.
    To check if the assumptions hold on your favourite small
    interval, visit
    \url{https://khumarahn.github.io/KWW26}.
\end{rmk}

\begin{rmk}
    For a fixed $\alpha$, the bound in Theorem~\ref{thm:one},
    up to a multiplicative constant, is of order
    \[
        \frac{\sum_{j=1}^n j^{-2\alpha}}{n^\alpha \sum_{j=1}^n j^{-\alpha}}
        \sim
        \begin{cases}
            n^{-\alpha}, & \alpha > 1, \\
            (n \log n)^{-1}, & \alpha = 1, \\
            n^{-1}, & 1/2 < \alpha < 1, \\
            (\log n) / n, & \alpha = 1/2, \\
            n^{-2\alpha}, & 0 < \alpha < 1/2
            .
        \end{cases}
    \]
\end{rmk}

\begin{rmk}
    \label{rmk:surprise}
    Our initial goal was to show that Theorem~\ref{thm:one} holds with rate $C n^{-\alpha}$,
    and that this rate is sharp. It is known to be sharp for $\alpha > 1$, and a simpler version
    of our argument shows that it is indeed sharp on the Young tower over $(1/2,1]$ for all $\alpha$
    (subject to the numerically verified conditions).
    It was surprising that the optimal rate for $\alpha \leq 1$ is better,
    and that the optimal rates on the Young tower and the original system disagree.
\end{rmk}

Let $m$ denote the Lebesgue measure on $[0,1]$, and
let $\cL$ denote the transfer operator for $T$ with respect to $m$,
so that for all $f \in L^1$ and $g \in L^\infty$,
\[
    \int \cL f \, g \, dm = \int f \, g \circ T \, dm
    .
\]
Write $X \lesssim Y$ if $X \leq C Y$ with a constant $C$
locally uniform in $\alpha$, and $X \asymp Y$ if $X \lesssim Y \lesssim X$.

The upper bound in Theorem~\ref{thm:one} is equivalent to
$\|\cL^n \rho\|_1 \lesssim \|\rho\|_{C^2} \frac{\sum_{j=1}^n j^{-2\alpha}}{n^\alpha \sum_{j=1}^n j^{-\alpha}}$
for all $\rho \in C^2([0, 1])$ with $\int \rho \, dm = 0$.

Let $h$ denote the density of the absolutely continuous invariant measure ($\cL h = h$),
normalized so that $\int_{1/2}^1 h(x) \; dx = 1$.

\begin{rmk}
    \label{rmk:ID}
    For $\alpha \in (0, 1)$, operator renewal theory describes the action of
    $\cL^n$ away from $0$ quite precisely~\cite{S02, G04b, G11, MT12, T15, T16}.
    For instance, by~\cite[Theorem~1.4]{T16}, for sufficiently
    regular $v$, uniformly on compact subsets of $(0, 1]$,
    \[
        \cL^n v
        = \int v \, dm \,
        \Bigl(
            d_0 n^{\alpha - 1} + d_1 n^{2\alpha - 2} + \cdots + d_q n^{(q+1)(\alpha-1)}
        \Bigr) \, h
        + O \Bigl( \frac{(\log n)^r}{n} \Bigr)
        ,
    \]
    where $r = 1$ for $\alpha \neq 1/2$ and $r = 2$ for $\alpha = 1/2$,
    and $q$, $d_1,\ldots,d_q$ are explicit constants.
    However, such a result does not yield memory loss.
\end{rmk}

\begin{rmk}
    \label{rmk:global-local}
    For $\alpha \leq 1$, see~\cite{BGL18,BL21} for weak convergence $T_*^n \mu \to \delta_0$
    for absolutely continuous probability measures $\mu$.
\end{rmk}

\begin{rmk}
    \label{rmk:CK25}
    For null recurrent Markov chains, rates of memory loss are proved in~\cite{CK25}
    using three different methods, each with its own strengths and limitations.
    Our proof adapts the simplest of these. Unlike the others, it yields sharp
    rates uniformly across the transition between finite and infinite invariant
    measure at $\alpha = 1$, at the cost of strong assumptions.
    Ironically, while the argument for Markov chains is completely elementary
    and takes about a page, its version for intermittent maps turned out to
    be far more involved: in addition to this paper, it forced us to write the
    long and delicate rigorous numerics part~\cite{KWW26}.
\end{rmk}

\begin{rmk}
    \label{rmk:Thaler}
    Thaler~\cite[Section~3]{T00} has a version of intermittent maps
    with explicitly known density, $h(x) = x^{-1 / \alpha} + (1+x)^{-1 / \alpha}$.
    For these maps, our assumptions can be verified analytically for all $\alpha$.
    However, formally our results do not cover Thaler's maps: in Section~\ref{sec:mem}
    we use that the right branch of $T$ is linear: this allows us to
    simplify the proofs.
\end{rmk}

Proof of Theorem~\ref{thm:one} takes the rest of the paper; it is organized as follows.
In Section~\ref{sec:cone} we prove that if $h$ satisfies some specific conditions,
then for all $v \colon (0,1) \to (0,\infty)$ with $\frac{v'}{v} \geq \frac{h'}{h}$
and $\frac{v''}{v} \leq \frac{h''}{h}$, $(\cL v)(x) \leq v(x)$ for all $x$ close to $1$.
In Section~\ref{sec:V} we verify these conditions using rigorous numerics
from~\cite{KWW26}.
In Section~\ref{sec:mem} we derive the upper bound in Theorem~\ref{thm:one} from the
monotonicity of $\cL^n v$, and in Section~\ref{sec:sharp} we prove sharpness.

\section{Invariant cone and monotonicity of transfer operator}
\label{sec:cone}

Denote $w = 1 / T'$ the inverse Jacobian of $T$.
For $x \in [0,1]$ let $y_1 < y_2$ be the two preimages of $x$ under $T$.
This section is subject to the following two assumptions on $h$.
Suppose that for each $x$:
\begin{equation}
    \label{eq:hwp}
    \Bigl[ \frac{h'}{h} w + w' \Bigr](y_1)
    \leq \Bigl[ \frac{h'}{h} w + w' \Bigr](y_2)
\end{equation}
and
\begin{equation}
    \label{eq:hwpp}
    \Bigl[ \frac{h''}{h} w^2 + 3 \frac{h'}{h} w' w + w'' w + (w')^2 \Bigr](y_1)
    \geq \Bigl[ \frac{h''}{h} w^2 + 3 \frac{h'}{h} w' w + w'' w + (w')^2 \Bigr](y_2)
    .
\end{equation}

The goal of this section is to prove the following statements:

\begin{lemma}
    \label{lem:77}
    Suppose that $v \colon (0,1) \to (0,\infty)$. Then
    \begin{equation}\label{eq:monotone_1}
        \frac{v'}{v} \geq \frac{h'}{h}
        \quad \implies \quad
        \frac{(\cL v)'}{\cL v} \geq \frac{h'}{h}
        .
    \end{equation}
    Moreover,
    \begin{equation}\label{eq:monotone_2}
        \frac{v'}{v} \geq \frac{h'}{h}
        \quad \text{and} \quad
        \frac{v''}{v} \leq \frac{h''}{h}
        \quad \implies \quad
        \frac{(\cL v)''}{\cL v} \leq \frac{h''}{h}
        .
    \end{equation}
\end{lemma}

\begin{thm}
    \label{thm:mon}
    There is $\delta > 0$, so that
    for all $v \colon (0,1) \to (0,\infty)$ with
    $\frac{v'}{v} \geq \frac{h'}{h}$ and $\frac{v''}{v} \leq \frac{h''}{h}$,
    we have $(\cL v)(x) \leq v(x)$ for all $x \in [1 - \delta, 1]$.
\end{thm}

Proofs of Lemma~\ref{lem:77} and Theorem~\ref{thm:mon} take the rest of this section.

\begin{proof}[Proof of Lemma~\ref{lem:77}]
    Note that $0 < w \leq 1$ and $w' = -T''/(T')^2 \leq 0$.
    Then
    \begin{align*}
        (\cL v) (x)
        &= \sum_{k=1,2}(v w) (y_k)
        , \\
        (\cL v)' (x)
        & = \sum_{k=1,2} (v' w^2 + v w w') (y_k)
        , \\
        (\cL v)'' (x)
        & = \sum_{k=1,2} \bigl( v'' w^3 + 3 v' w' w^2 + v w'' w^2 + v (w')^2 w \bigr) (y_k)
        .
    \end{align*}
    Using $\frac{v'}{v} \geq \frac{h'}{h}$,
    \[
        \frac{(\cL v)'}{\cL v}(x)
        = \frac{\bigl[ \frac{v'}{v} w + w' \bigr](y_1)}{1 + \frac{(v w)(y_2)}{(v w)(y_1)}}
        + \frac{\bigl[ \frac{v'}{v} w + w' \bigr](y_2)}{1 + \frac{(v w)(y_1)}{(v w)(y_2)}}
        \geq \frac{\bigl[ \frac{h'}{h} w + w' \bigr](y_1)}{1 + \frac{(v w)(y_2)}{(v w)(y_1)}}
        + \frac{\bigl[ \frac{h'}{h} w + w' \bigr](y_2)}{1 + \frac{(v w)(y_1)}{(v w)(y_2)}}
        .
    \]
    By~\eqref{eq:hwp}, and since $\frac{1}{1+z} + \frac{1}{1+z^{-1}}=1$ for all $z\in [0,\infty]$,
    the right hand side is a monotone decreasing function of $\frac{v(y_1)}{v(y_2)}$.
    However, $\frac{v'}{v} \geq \frac{h'}{h}$ implies $\frac{v(y_1)}{v(y_2)} \leq \frac{h(y_1)}{h(y_2)}$, so
    \[
        \frac{(\cL v)'}{\cL v}(x)
        \geq \frac{\bigl[ \frac{h'}{h} w + w' \bigr](y_1)}{1 + \frac{(h w)(y_2)}{(h w)(y_1)}}
        + \frac{\bigl[ \frac{h'}{h} w + w' \bigr](y_2)}{1 + \frac{(h w)(y_1)}{(h w)(y_2)}}
        = \frac{(\cL h)'}{\cL h}(x)
        ,
    \]
    which proves \eqref{eq:monotone_1}.

    Similarly, using $\frac{v'}{v} \geq \frac{h'}{h}$ and $\frac{v''}{v} \leq \frac{h''}{h}$ and $w' \leq 0$,
    \begin{align*}
        \frac{(\cL v)''}{\cL v}(x)
        & = \sum_{k=1,2} \frac{\bigl[ \frac{v''}{v} w^2 + 3 \frac{v'}{v} w' w + w'' w + (w')^2 \bigr](y_k)}{1 + \frac{(v w)(y_{3-k})}{(v w)(y_k)}}
        \\
        & \leq \sum_{k=1,2} \frac{\bigl[ \frac{h''}{h} w^2 + 3 \frac{h'}{h} w' w + w'' w + (w')^2 \bigr](y_k)}{1 + \frac{(v w)(y_{3-k})}{(v w)(y_k)}}
        .
    \end{align*}
    By~\eqref{eq:hwpp}, the right hand side is a monotone increasing function of $\frac{v(y_1)}{v(y_2)}$
    (treat it as a variable with everything else fixed),
    and since $\frac{v(y_1)}{v(y_2)} \leq \frac{h(y_1)}{h(y_2)}$,
    \begin{align*}
        \frac{(\cL v)''}{\cL v}(x)
        & \leq \sum_{k=1,2} \frac{\bigl[ \frac{h''}{h} w^2 + 3 \frac{h'}{h} w' w + w'' w + (w')^2 \bigr](y_k)}{1 + \frac{(h w)(y_{3-k})}{(h w)(y_k)}}
        = \frac{(\cL h)''}{\cL h}(x)
        ,
    \end{align*}
    which proves \eqref{eq:monotone_2}.
\end{proof}

We are now ready for:
\begin{proof}[Proof of Theorem~\ref{thm:mon}]
    Let $u = v/h$.
    Note that
    \begin{equation}
        \label{eq:vhp}
        u'
        = \Bigl( \frac{v}{h} \Bigr)'
        = \frac{v'}{h} - \frac{vh'}{h^2}
        = \frac{v}{h} \Bigl[
            \frac{v'}{v} - \frac{h'}{h}
        \Bigr]
        \geq 0
    \end{equation}
    and
    \[
        u''
        = \Bigl( \frac{v}{h} \Bigr)''
        = \frac{v''}{h} - \frac{v'h'}{h^2}
        -\frac{v'h'}{h^2}
        -\frac{vh''}{h^2}
        + 2\frac{v(h')^2}{h^3}
        =\frac{v}{h} \Bigl[
            \frac{v''}{v} - \frac{h''}{h}
            - 2 \frac{h'}{h} \Bigl(
                \frac{v'}{v} - \frac{h'}{h}
            \Bigr)
        \Bigr]
        .
    \]

    Then, with some constant $C_g > 0$, on the interval $[y_1(1/2),1]$,
    \begin{equation}
        \label{eq:vhpp}
        u''
        \leq - 2 \frac{h'}{h} u'
        \leq C_g u'
        .
    \end{equation}

    To see how~\eqref{eq:vhp} and~\eqref{eq:vhpp} imply the result,
    using $\cL h = h$, write the inequality $(\cL v)(x) \leq v(x)$ as
    \begin{equation}
        \label{eq:wyu}
        w(y_2)h(y_2)[u(y_2) - u(x)]
        \leq w(y_1)h(y_1)[u(x) - u(y_1)]
        .
    \end{equation}
    If $x = 1$ then $y_2 = 1$ and $y_1 = 1 / 2$, the left hand side vanishes.
    Since $u' \geq 0$, the right-hand side is non-negative, so $(\cL v)(x) \leq v(x)$.

    Equation~\eqref{eq:vhpp} ensures this can be expanded to some neighborhood $[1 - \delta, 1]$
    independently of $v$. Indeed, it implies $(e^{-C_g t} u'(t))' \leq 0$, so
    $u'(t) \leq u'(x) e^{C_g(t-x)}$ for $t \geq x$, and $u'(t) \geq u'(x) e^{-C_g(x-t)}$ for $t \leq x$.

    By the inequalities above, we obtain
    \[
        u(y_2) - u(x)
        = \int_x^{y_2} u'(t) \, dt
        \leq \int_x^{y_2} u'(x) e^{C_g(t - x)} \, dt
        = u'(x) \frac{e^{C_g(y_2-x)}-1}{C_g}
        .
    \]
    Similarly,
    \[
        u(x) - u(y_1)
        = \int_{y_1}^x u'(t) \, dt
        \geq \int_{y_1}^x u'(x) e^{- C_g(x - t)} \, dt
        = u'(x)\frac{1-e^{C_g(y_1-x)}}{C_g}
        .
    \]
    Thus~\eqref{eq:wyu} holds for all $x \in [1 - \delta, 1]$
    with $\delta \in (0, 1/2]$ sufficiently small so that
    \[
        \sup_{x \in [1-\delta, 1]} w(y_2) h(y_2)(e^{C_g(y_2-x)}-1)
        \leq  \inf_{x \in [1-\delta, 1]} w(y_1) h(y_1)(1-e^{C_g(y_1-x)})
        ,
    \]
    which is possible because for small $\delta$, the left hand side is of order $\delta$,
    while the right hand side is bounded below.
\end{proof}

\section{Verification of (\ref{eq:hwp}) and (\ref{eq:hwpp})}
\label{sec:V}

In this section we verify~\eqref{eq:hwp} and~\eqref{eq:hwpp}, assuming that
\begin{equation}
    \label{eq:able-abel}
    h' \leq 0
    , \quad
    h'' \geq 0
    , \quad
    \Bigl(\frac{h'}{h}\Bigr)' \geq 0
    \quad \text{and} \quad
    \Bigl(\frac{h''}{h}\Bigr)' \leq 0
    \quad \text{on} \quad (0,1]
    .
\end{equation}
In turn, \eqref{eq:able-abel} is verified by rigorous numerics in~\cite{KWW26},
for a small interval of $\alpha$ at a time.
Both~\eqref{eq:hwp} and~\eqref{eq:hwpp} follow immediately from~\eqref{eq:able-abel}
and the following lemma:

\begin{lemma}
    \label{lem:CC}
    For $x \in (0, 1]$, condition~\eqref{eq:hwp} is equivalent to
    \begin{equation}
        \label{eq:C1}
        \frac{h'(x)}{h(x)}
        \leq \Bigl[ \frac{h'}{h} w + w' \Bigr] (y_2)
        = \frac{1}{2} \frac{h'(y_2)}{h(y_2)}
        ,
    \end{equation}
    and condition~\eqref{eq:hwpp} is equivalent to
    \begin{equation}
        \label{eq:C2}
        \frac{h''(x)}{h(x)}
        \geq \Bigl[ \frac{h''}{h} w^2 + 3 \frac{h'}{h} w' w + w'' w + (w')^2 \Bigr] (y_2)
        = \frac{1}{4} \frac{h''(y_2)}{h(y_2)}
        .
    \end{equation}
\end{lemma}

\begin{proof}
    Differentiating $\cL h = h$, as in the proof of Lemma~\ref{lem:77}, and using
    $\cL h = h$ once more in the form $h(x) = (h w) (y_1) + (h w) (y_2)$, we obtain
    \begin{align*}
        \frac{h'}{h} (x)
        & = \frac{1}{h(x)} \sum_{k = 1,2} \Bigl[ \frac{h'}{h} w + w' \Bigr] (y_k) (h w) (y_k)
        , \\
        \frac{h''}{h} (x)
        & = \frac{1}{h(x)} \sum_{k = 1,2} \Bigl[ \frac{h''}{h} w^2 + 3 \frac{h'}{h} w' w + w'' w + (w')^2 \Bigr] (y_k) (h w) (y_k)
        .
    \end{align*}
    So $h' / h$ and $h'' / h$ at $x$ are weighted averages of the two quantities compared
    in~\eqref{eq:hwp} and in~\eqref{eq:hwpp}, with positive weights
    $(h w) (y_k) / h(x)$ summing to one.
    For weights $a_1, a_2 > 0$, $a_1 + a_2 = 1$, a weighted average satisfies
    $a_1 A_1 + a_2 A_2 \leq A_2$ if and only if $A_1 \leq A_2$, and similarly
    $a_1 A_1 + a_2 A_2 \geq A_2$ if and only if $A_1 \geq A_2$.
    This proves~\eqref{eq:C1} and~\eqref{eq:C2}.
    The equalities on the right hand side use
    $w \equiv 1 / 2$ and $w' \equiv w'' \equiv 0$ on the right branch.
\end{proof}

\section{Memory loss}
\label{sec:mem}

In this section we assume~\eqref{eq:hwp}, \eqref{eq:hwpp}, $h' \leq 0$ and $h'' \geq 0$,
so that Theorem~\ref{thm:mon} holds.
Denote $S_\alpha(n) = \sum_{j=1}^n j^{-\alpha}$ and
\[
    R_\alpha(n) = \frac{S_{2\alpha}(n)}{n^\alpha S_\alpha(n)}
    .
\]
We prove:

\begin{thm}
    \label{thm:MLrho}
    Suppose that $\rho \colon [0, 1] \to \R$ is $C^2$ with
    $\int_0^1 \rho(x) \, dx = 0$, or that $\rho$ is supported on $Y = [1/2, 1]$,
    $C^2$ on $Y$, with $\int_Y \rho(y) \, dy = 0$. Then
    \[
        \|\cL^n \rho\|_1
        \lesssim \|\rho\|_{C^2} \, R_\alpha(n)
        .
    \]
\end{thm}

Let $\delta$ be as in Theorem~\ref{thm:mon}, and let $Y_\delta = [1 - \delta, 1]$.
Without losing generality, suppose that $\delta = 2^{-N}$ with $N \geq 1$,
so that the first return map to $Y_\delta$ is full branch.

Let $H_\delta = \{u \colon Y_\delta \to (0, \infty): u' \geq 0,
\ u(1 - \delta) \geq \frac{1}{2} u(1) \text{ and } u'' \leq 0 \}$.

\begin{rmk}
    \label{rmk:vmon}
    Suppose $u \in H_\delta$ (extended by $0$ outside $Y_\delta$).
    The second branch of $T$ is linear, and
    \[
        (\cL^n u)(y)
        = \frac{u(1 - 2^{-n}(1 - y))}{2^n}
        \quad \text{for} \quad
        n \leq N
        .
    \]
    It is easy to see that $\cL^N u$ satisfies
    the assumptions of Theorem~\ref{thm:mon},
    hence $(\cL^{n+1} u)(y) \leq (\cL^n u)(y)$
    for all $y \in Y_\delta$ and $n \geq N$.
    In turn, for $0 \leq n < N$, this monotonicity holds because of
    $u(1 - \delta) \geq \frac{1}{2} u(1)$.
\end{rmk}

The core component of the proof of Theorem~\ref{thm:MLrho} is an efficient bound on
$\|\cL^{n+\ell} u - \cL^n u\|_1$ for $u \in H_\delta$ (Lemma~\ref{lem:Lnell} below).

Let $\tau(y) = \inf \{j \geq 1 : T^j (y) \in Y\}$ be the first return time to $Y$.
For $A \subset [0,1]$ let $\bI_A \colon v \mapsto v 1_A$ be the restriction operator.
Define $Q_n = \cL^n \bI_{Y \cap \{\tau \geq n\}}$. We use the following renewal identity:
for $u$ supported on $Y$,
\begin{equation}
    \label{eq:un}
    \cL^n u = \sum_{k=1}^n Q_k u_{n-k}
    , \quad \text{where} \quad
    u_n = \bI_Y \cL^n u
    .
\end{equation}
Let $p = \floor{n/2}$. For $n \geq 2$ and $\ell \geq 1$, write
\begin{align*}
    \cL^{n+\ell} u - \cL^n u
    & = \sum_{k=p+1}^{n+\ell} Q_k u_{n+\ell-k}
    - \sum_{k=p+1}^n Q_k u_{n - k}
    - \sum_{k=1}^p Q_k (u_{n - k} - u_{n + \ell - k})
    \\
    & = - \sum_{k=p+1}^n (Q_k - Q_{k+\ell}) u_{n-k}
    - \sum_{k=1}^p Q_k (u_{n - k} - u_{n + \ell - k})
    + \sum_{k=1}^\ell Q_{p+k} u_{n - p + \ell - k}
    \\
    & = - E - B + A
    .
\end{align*}
We expect that for $u \in H_\delta$, all $A, B, E$ are nonnegative, and therefore
$\| \cL^{n+\ell} u - \cL^n u \|_1 \leq 2 \|A\|_1$. However, our proof is not sufficient
for the nonnegativity of $B$. Instead, $A \geq 0$ is immediate, Lemma~\ref{lem:E} below
gives $E \geq 0$ for sufficiently large $n$, and since $\int (\cL^{n+\ell} u - \cL^n u) \, dm = 0$,
\begin{equation}
    \label{eq:2AB}
    \| \cL^{n+\ell} u - \cL^n u \|_1
    \leq 2 \|A\|_1 + 2 \|B_-\|_1
    .
\end{equation}

\begin{lemma}
    \label{lem:E}
    There is $n_0 \geq 2$ such that $E \geq 0$
    for all $u \in H_\delta$, $n \geq n_0$ and $\ell \geq 1$.
\end{lemma}

\begin{proof}
    Write $\cL v = \cL_1 v + \cL_2 v$, where
    $\cL_1 v = \cL (v 1_{(0, 1/2]})$ and $\cL_2 v = \cL (v 1_{(1/2, 1]})$.
    Note that $Q_1 = \cL_2$, and $Q_k = \cL_1^{k-1} Q_1$ for $k \geq 2$.

    Let $y_1$, $y_2$ denote the preimages of $x$, and $w = 1 / T'$
    as in Section~\ref{sec:cone}.

    The function $f = Q_1 h$, $x \mapsto \frac{1}{2} h(y_2)$
    is positive and smooth.
    Since $x - y_1 = 2^{1/\alpha} y_1^{1 + 1/\alpha}$ and
    $1 - w(y_1) \asymp y_1^{1/\alpha}$, with some $c_1, c_2 > 0$,
    \begin{align*}
        (Q_1 h - Q_2 h)(x)
        & = f(x) - f(y_1) w(y_1)
        = f(y_1)(1 - w(y_1)) - \bigl(f(y_1) - f(x)\bigr)
        \\
        & \geq c_1 y_1^{1/\alpha} - c_2 y_1^{1 + 1/\alpha}
        .
    \end{align*}
    The above is nonnegative on $[0, \eps]$ for $\eps > 0$ sufficiently small.

    For $v = u_{n-k}$, by Remark~\ref{rmk:vmon} and Lemma~\ref{lem:77},
    $v/h$ is nondecreasing on $Y$.
    Since $y_1 \leq x$, we have
    $\frac{Q_1 v (y_1)}{Q_1 h(y_1)} \leq \frac{Q_1 v (x)}{Q_1 h(x)}$,
    and thus $Q_1 v - Q_2 v \geq 0$ on $[0, \eps]$ as well.

    Now, write $(Q_j - Q_{j+1}) v = \cL_1^{j-1} (Q_1 - Q_2) v$.
    This is nonnegative for $j$ large enough so that the $(j-1)$-th preimage of
    every point under the left branch lies in $[0,\eps]$.
    Summing over $j$ gives $(Q_k - Q_{k+\ell}) u_{n-k} \geq 0$
    for all sufficiently large $k$, and the result follows.
\end{proof}

Let $\tau_\delta(y) = \inf \{j \geq 1 : T^j (y) \in Y_\delta\}$
be the first return time to $Y_\delta$.

\begin{lemma}
    \label{lem:stopping}
    $\sup_Y \cL^n 1_{Y_\delta \cap \{ \tau_\delta \geq n \}} \lesssim n^{-\alpha - 1}$
    for $n \geq 1$.
\end{lemma}

\begin{proof}
    Suppose $y \in Y_\delta$ and $\tau_\delta(y) \geq n$.
    Observe that either $n \leq N$ or $T^{n-j}(y) \not \in Y$ for some $1 \leq j \leq N$.
    Fix $n > 2N$ and write
    \[
        G_n = \{ y \in Y_\delta : \tau_\delta(y) \geq n ,\; T^n(y) \in Y \}
        .
    \]
    Then
    \[
        G_n \subset \cup_{j=0}^{N-1} E_{n-j}
        , \quad
        E_k = \{ y \in Y_\delta : \tau_\delta(y) \geq k
            ,\; T^{k-1}(y) \not \in Y
            ,\; T^k(y) \in Y
        \}
        .
    \]

    For $y \in Y_\delta \cap \{ \tau_\delta > N \}$,
    let $\tau_1$, $\tau_1 + \tau_2$, \ldots denote the times $k \geq 1$
    when $T^{k+N-1}(y)$ enters $Y$ from $[0, 1/2)$, and let $s$ count
    such entries up to hitting $Y_\delta$, so that
    $N - 1 + \tau_1 + \ldots + \tau_s = \tau_\delta(y)$.
    Using the Markov structure of $T$ and bounded distortion,
    by Lemma~\ref{lem:time} on $Y_\delta \cap \{ \tau_\delta > N \}$ with normalized
    Lebesgue measure,
    \[
        \sup_Y \cL^k 1_{E_k} \lesssim m(E_k) \lesssim (k - N + 1)^{-\alpha - 1}
        .
    \]
    Thus
    \begin{align*}
        \sup_Y \cL^n 1_{Y_\delta \cap \{ \tau_\delta \geq n \}}
        & = \sup_Y \cL^n 1_{G_n}
        \leq \sup_Y \sum_{j=0}^{N-1} \cL^j (\cL^{n-j} 1_{E_{n-j}})
        \\
        & \lesssim \sum_{j=0}^{N-1} \sup_Y \cL^{n-j} 1_{E_{n-j}}
        \lesssim n^{-\alpha - 1}
        .
        \qedhere
    \end{align*}
\end{proof}

\begin{lemma}
    \label{lem:un}
    For $u \in H_\delta$ and $k \geq 0$,
    \[
        \sup_Y u_k
        \asymp \inf_{Y_\delta} u_k
        \asymp \frac{\|u\|_\infty}{S_\alpha(k + 1)}
        .
    \]
\end{lemma}

\begin{proof}
    Let $\Delta_\delta = \{ (y, j) : y \in Y_\delta, 0 \leq j < \tau_\delta(y) \}$
    be the tower over $Y_\delta$, and let $\cL_\delta$ be the transfer operator with respect
    to $m_{\Delta_\delta} = m|_{Y_\delta} \times \text{counting}$.

    By bounded distortion, $\sup_Y \cL^k u \asymp \inf_{Y_\delta} \cL^k u$ for all $k \geq 0$.
    Using Remark~\ref{rmk:vmon},
    $\cL_\delta^k u (y, j) = \cL^{k-j} u(y) \geq \inf_{Y_\delta} \cL^k u \gtrsim \sup_Y u_k$
    for all $0 \leq j \leq k$, so
    \[
        \|u\|_\infty
        \gtrsim \int_{\Delta_\delta} \cL_\delta^k u \, dm_{\Delta_\delta}
        \gtrsim \sup_Y u_k \sum_{j=0}^k m(Y_\delta \cap \{\tau_\delta > j\})
        \gtrsim \sup_Y u_k \, S_\alpha(k + 1)
        ,
    \]
    which gives the upper bound.

    For the lower bound, by Lemma~\ref{lem:stopping},
    $m(Y_\delta \cap \{\tau_\delta = i\})
    = \int_{Y_\delta} \cL^i 1_{Y_\delta \cap \{\tau_\delta \geq i\}} \, dm
    \lesssim i^{-\alpha - 1}$
    for $i \geq 1$, so summing over $i > j$ gives
    \[
        m(Y_\delta \cap \{\tau_\delta > j\}) \lesssim (j + 1)^{-\alpha}
        .
    \]

    The case $k = 0$ is immediate. Suppose $K \geq 2$ and $k \geq 1$.
    Since $u \geq \frac{1}{2} \|u\|_\infty$ on $Y_\delta$,
    \begin{align*}
        m(Y_\delta) \|u\|_\infty
        & \lesssim \int_{\Delta_\delta} \cL_\delta^{Kk} u \, dm_{\Delta_\delta}
        \\
        & =  \sum_{j=0}^{(K-1)k} \int_{Y_\delta \cap \{\tau_\delta > j\}} \cL^{Kk - j} u \, dm
        + \sum_{j=(K-1)k+1}^{Kk} \int_{Y_\delta \cap \{\tau_\delta > j\}} \cL^{Kk - j} u \, dm
        .
    \end{align*}
    For $0 \leq j \leq (K-1)k$, Remark~\ref{rmk:vmon} gives $\cL^{Kk - j} u \leq \cL^k u$ on $Y_\delta$,
    so the first sum is $\lesssim (\sup_{Y_\delta} \cL^k u) S_\alpha(Kk)
    \leq K (\sup_{Y_\delta} \cL^k u) S_\alpha(k)$.
    For $(K-1)k < j \leq Kk$, writing $r = Kk - j + 1$, using the upper bound and
    $S_\alpha(r) \geq \max\{1, r^{1 - \alpha}\}$, the second sum is
    $\lesssim \|u\|_\infty ((K - 1)k)^{-\alpha} \sum_{r=1}^k S_\alpha(r)^{-1}
    \lesssim \|u\|_\infty (K - 1)^{-\alpha}$.
    Overall,
    \[
        m(Y_\delta) \|u\|_\infty
        \lesssim K \bigl( \sup_{Y_\delta} \cL^k u \bigr) S_\alpha(k)
        + \|u\|_\infty (K - 1)^{-\alpha}
        .
    \]
    Choosing $K$ large enough yields the required lower bound.
\end{proof}

\begin{lemma}
    \label{lem:A}
    For $u \in H_\delta$, $n \geq 2$ and $\ell \geq 1$,
    \[
        \|A\|_{1}
        \lesssim \|u\|_{\infty} \frac{\ell}{n^{\alpha} S_\alpha(n)}
        .
    \]
\end{lemma}

\begin{proof}
    For $1 \leq k \leq \ell$, we have $p + k \geq n/2$ and $n - p + \ell - k \geq n/2$, so
    by Lemma~\ref{lem:un},
    \begin{align*}
        \int Q_{p+k} \, u_{n-p+\ell-k} \, dm
        & = \int u_{n-p+\ell-k} 1_{Y \cap \{ \tau \geq p+k \}} \, dm
        \leq m(Y \cap \{ \tau \geq p + k \}) \sup_Y u_{n-p+\ell-k}
        \\
        & \lesssim (p+k)^{-\alpha} S_\alpha(n-p+\ell-k+1)^{-1} \|u\|_\infty
        \lesssim n^{-\alpha} S_\alpha(n)^{-1} \|u\|_\infty
        .
    \end{align*}
    Summing over $1 \leq k \leq \ell$ yields the result.
\end{proof}

\begin{lemma}
    \label{lem:um}
    Let $u \in H_\delta$ and $n, \ell \geq 1$. Then
    \[
        \sup_Y \, (u_n - u_{n + \ell})_-
        \lesssim \|u\|_\infty \sum_{k=n+1}^{n+\ell}
        \frac{k^{-\alpha-1}}{S_\alpha(n + \ell - k + 1)}
        \lesssim \|u\|_\infty \frac{\min\{\ell^\alpha, \ell\}}{n^{\alpha + 1}}
        .
    \]
\end{lemma}

\begin{proof}
    Let $\Delta_\delta$, $m_{\Delta_\delta}$ and $\cL_\delta$ be as in the proof of Lemma~\ref{lem:un}.

    The projection $\pi(y, k) = T^k(y)$ satisfies
    $\pi_* \cL_\delta = \cL \pi_*$,
    and $(\cL_\delta^j u)(y, 0) = (\cL^j u)(y)$ for all $y \in Y_\delta$.
    Further, $(\cL_\delta^n u)(y, k) = (\cL^{n-k} u)(y)$
    for $0 \leq k \leq n$, and $(\cL_\delta^n u)(y, k) = 0$ for $k > n$.
    Thus
    \[
        (\cL_\delta^n u - \cL_\delta^{n+\ell} u)(y, k)
        =
        \begin{cases}
            0, & k > n + \ell \\
            -\cL^{n+\ell-k} u(y), & n + 1 \leq k \leq n + \ell \\
            (\cL^{n-k} u - \cL^{n+\ell-k} u)(y), & 0 \leq k \leq n \\
        \end{cases}
    \]
    By Remark~\ref{rmk:vmon}, the bottom line is nonnegative.
    So the negative part of $u_n - u_{n+\ell}$ can only come from
    the middle line. Using $\pi_* \cL_\delta = \cL \pi_*$,
    \[
        \sup_Y \, (u_n - u_{n + \ell})_-
        \leq \sum_{k=n+1}^{n+\ell} \sup_{Y_\delta} \cL^{n + \ell - k} u
        \, \sup_Y \cL^k 1_{Y_\delta \cap \{\tau_\delta \geq k\}}
        .
    \]
    The first inequality now follows from Lemmas~\ref{lem:un} and~\ref{lem:stopping},
    and the second follows from $S_\alpha(r) \geq \max\{1, r^{1 - \alpha}\}$.
\end{proof}

\begin{lemma}
    \label{lem:B}
    For $u \in H_\delta$, $n \geq 2$ and $\ell \geq 1$,
    \[
        \| B_- \|_1
        \lesssim \|u\|_\infty \min\{ \ell^\alpha, \ell \}
        \sum_{k=1}^{p} k^{-\alpha} (n-k)^{-\alpha-1}
        \lesssim \|u\|_\infty \min\{ \ell^\alpha, \ell \} \, n^{-\alpha - 1} S_\alpha(n)
        .
    \]
\end{lemma}

\begin{proof}
    Let $v_k = u_{n-k} - u_{n+\ell-k}$ and using $(Q_k v_k)_- \leq Q_k [(v_k)_-]$, write
    \[
        \| B_- \|_1
        \leq \sum_{k=1}^p \int Q_k [(v_k)_-] \, dm
        = \sum_{k=1}^p \int (v_k)_- 1_{Y \cap \{ \tau \geq k \}} \, dm
        .
    \]
    Now, $\sup_Y (v_k)_- \lesssim \|u\|_\infty \min\{\ell^\alpha, \ell\}(n-k)^{-\alpha-1}$
    by Lemma~\ref{lem:um}, and $m(Y \cap \{ \tau \geq k \}) \lesssim k^{-\alpha}$.
    Since $n - k \geq n/2$ for $k \leq p$, the result follows.
\end{proof}

\begin{lemma}
    \label{lem:Lnell}
    For $u \in H_\delta$ and $n, \ell \geq 1$,
    \[
        \|\cL^{n+\ell} u - \cL^n u\|_1
        \lesssim \|u\|_\infty \Bigl(
            \frac{\ell}{n^\alpha S_\alpha(n)}
            + \min\{\ell^\alpha, \ell\} \, n^{-\alpha - 1} S_\alpha(n)
        \Bigr)
        .
    \]
\end{lemma}

\begin{proof}
    For $n \geq n_0$, this follows from~\eqref{eq:2AB} and Lemmas~\ref{lem:E}, \ref{lem:A} and~\ref{lem:B}.
    For $n < n_0$, it is trivial since $\|\cL^{n+\ell} u - \cL^n u\|_1 \leq 2 \|u\|_1 \lesssim \|u\|_\infty$.
\end{proof}

\begin{cor}
    \label{cor:wLw}
    For $w \in C^2(Y)$ and $n, \ell \geq 1$,
    \[
        \|\cL^n ( w - \cL^\ell w ) \|_1
        \lesssim \|w\|_{C^2} \Bigl(
            \frac{\ell}{n^\alpha S_\alpha(n)}
            + \min\{\ell^\alpha, \ell\} \, n^{-\alpha - 1} S_\alpha(n)
        \Bigr)
        .
    \]
\end{cor}

\begin{proof}
    Assume $w \not\equiv 0$ and set
    $w_\delta(y) = 2^{N - 1} w \bigl( 1 - 2^{N - 1} (1 - y) \bigr) 1_{Y_\delta}(y)$,
    so that $\cL^{N - 1} w_\delta = w$ and $\|w_\delta\|_{C^2(Y_\delta)} \lesssim \|w\|_{C^2}$.
    Decompose $w_\delta = u_1 - u_2$ on $Y_\delta$ with
    $u_2(y) = \|w_\delta\|_{C^2(Y_\delta)} (3 + 3y - y^2)$ and $u_1 = w_\delta + u_2$;
    then $u_1, u_2 \in H_\delta$ and $\|u_1\|_\infty, \|u_2\|_\infty \lesssim \|w\|_{C^2}$.
    Since $\cL^n (w - \cL^\ell w) = \cL^{n + N - 1} (u_1 - \cL^\ell u_1) - \cL^{n + N - 1} (u_2 - \cL^\ell u_2)$,
    applying Lemma~\ref{lem:Lnell} to $u_1$ and $u_2$ yields the claim.
\end{proof}

\begin{proof}[Proof of Theorem~\ref{thm:MLrho}]
    We assume that $\rho$ is supported on $Y = [1/2, 1]$.
    This does not lose generality, because every centered smooth observable
    on $[0,1]$ is an image under $\cL$ of a smooth centered observable on $Y$.

    Let $\tau(y) = \inf \{k \geq 1 : T^k(y) \in Y\}$ be the first return time to
    $Y$, and $F = T^\tau \colon Y \to Y$ the first return map.
    Let $m_Y$ be the Lebesgue measure on $Y$ normalized to probability.

    For each $k \geq 1$, the set $\{\tau = k\}$ is the interval
    $a_k = \bigl( \frac{1 + x_k}{2}, \frac{1 + x_{k-1}}{2} \bigr]$,
    where $x_k \asymp k^{-\alpha}$ is the $k$-th preimage of $1$ under the left branch of $T$.
    Each branch $F \colon a_k \to Y$ is onto with $|F'| \asymp k^{1 + \alpha}$ and
    $m_Y(a_k) \asymp k^{-1 - \alpha}$.

    Let $L$ be the transfer operator for $F$ with respect to $m_Y$.
    It is a standard result that $\|L^k v\|_{C^2}$ with $v \in C^2$, $\int v \, dm_Y = 0$,
    decays exponentially uniformly in $\alpha$.
    (It is not very easy to locate a reference with uniform constants in the literature, but
    for example, \cite[Corollary~4.8]{K16} applies since the inverse branches
    $\psi_k \colon Y \to a_k$ are uniformly contracting:
    $\|\psi_k'\|_\infty \leq 1/2$, and have bounded $C^2$ distortion:
    $\sup_k \|\psi_k'' / \psi_k'\|_\infty$, $\sup_k \|\psi_k''' / \psi_k'\|_\infty$
    are bounded uniformly in $\alpha$.)

    Hence the $L$-invariant probability density $h_Y$ is in $C^2$, and the series
    $\chi = \sum_{k \geq 0} L^k \rho$ converges in $C^2$ uniformly in $\alpha$, with $\rho = \chi - L \chi$
    and $\|\chi\|_{C^2} \lesssim \|\rho\|_{C^2}$.
    Let
    \[
        \tchi = \chi - \frac{\chi(1/2)}{h_Y(1/2)} h_Y
        .
    \]
    This way, $\tchi(1/2) = 0$ and still $\rho = \tchi - L \tchi$.
    Since $\tchi \in C^2(Y)$ and $\tchi(1/2) = 0$, we have
    $\sup_{a_k} |\tchi| \lesssim \|\rho\|_{C^2} k^{-\alpha}$.
    Let $\tchi_k = \tchi 1_{a_k}$, then
    $\|\tchi_k\|_1 \leq m(a_k) \sup_{a_k} |\tchi| \lesssim \|\rho\|_{C^2} k^{-1 - 2\alpha}$.

    Using $L \tchi = \sum_{k \geq 1} \cL^k \tchi_k$,
    \[
        \rho = \tchi - L \tchi = \sum_{k \geq 1} (\tchi_k - \cL^k \tchi_k)
        .
    \]
    Denote $w_k = \cL^k \tchi_k$. Note that these are supported on $Y$
    and are $C^2$. Moreover,
    $\|w_k\|_{C^2} \lesssim \|\rho\|_{C^2} k^{-1 - 2\alpha}$.

    By Corollary~\ref{cor:wLw}, for $k \leq n / 2$,
    \begin{align*}
        \|\cL^n (\tchi_k - \cL^k \tchi_k)\|_1
        & = \|\cL^{n - k} (w_k - \cL^k w_k)\|_1
        \\
        & \lesssim \|\rho\|_{C^2} k^{-1 - 2\alpha} \Bigl(
            \frac{k}{n^\alpha S_\alpha(n)}
            + \min\{k^\alpha, k\} \, n^{-\alpha - 1} S_\alpha(n)
        \Bigr)
        .
    \end{align*}
    For $k > n / 2$, we use instead
    $\|\cL^n (\tchi_k - \cL^k \tchi_k)\|_1
    \leq 2 \|\tchi_k\|_1 \lesssim \|\rho\|_{C^2} k^{-1 - 2\alpha}$.
    Summing over $k \geq 1$,
    \begin{align*}
        \|\cL^n \rho\|_1
        & \lesssim \|\rho\|_{C^2} \Bigl(
            \frac{1}{n^\alpha S_\alpha(n)} \sum_{k \leq n/2} k^{-2\alpha}
            + n^{-\alpha - 1} S_\alpha(n) \sum_{k \leq n/2} k^{-1 - \alpha}
            + \sum_{k > n/2} k^{-1 - 2\alpha}
        \Bigr)
        \\
        & \lesssim \|\rho\|_{C^2} \bigl( R_\alpha(n) + n^{-\alpha - 1} S_\alpha(n) + n^{-2\alpha} \bigr)
        ,
    \end{align*}
    where we used $k^{-1 - 2\alpha} \min\{k^\alpha, k\} \leq k^{-1 - \alpha}$.
    It remains to bound the right hand side.
    By Cauchy--Schwarz inequality, $S_\alpha(n)^2 \leq n S_{2\alpha}(n)$,
    thus $n^{-\alpha - 1} S_\alpha(n) \leq R_\alpha(n)$.
    Next, $S_\alpha(n) = \sum_{j=1}^n j^{-\alpha} \leq n^\alpha S_{2\alpha}(n)$
    yields $n^{-2\alpha} \leq R_\alpha(n)$.
    Thus $\|\cL^n \rho\|_1 \lesssim \|\rho\|_{C^2} R_\alpha(n)$,
    as required.
\end{proof}

\section{Sharpness}
\label{sec:sharp}

Under the assumptions of Section~\ref{sec:mem}, we prove that the rate $R_\alpha(n)$ is sharp
for all $\alpha > 0$:

\begin{thm}
    \label{thm:sharp}
    There exist probability measures $\mu, \nu$ with $C^\infty$ densities on $[0, 1]$ such that
    \[
        \| T_*^n \mu - T_*^n \nu \|_{\TV}
        \gtrsim R_\alpha(n)
        \quad \text{for all } n \geq 1
        .
    \]
\end{thm}

Let $x_k$ be the $k$-th preimage of $1$ under the left branch of $T$
(with $x_0 = 1$, $x_1 = 1/2$, and $x_k \asymp k^{-\alpha}$).

\begin{lemma}
    \label{lem:delay_low}
    Let $c_0, C_0 > 0$. There exist $M_0 \geq 1$ and $c_1 > 0$ such that for every
    function $u$ satisfying $c_0 1_Y \leq u \leq C_0 1_Y$, every $n \geq 0$,
    $\ell \geq 1$ and $k \geq M_0 (n + \ell)$,
    \[
        \int_0^{x_k} (\cL^{n+\ell} u - \cL^n u) \, dm
        \geq \frac{c_1 \ell}{k^\alpha S_\alpha(n + \ell)}
        .
    \]
\end{lemma}

\begin{proof}
    Denote $y_j = (x_j + 1) / 2$.
    Iterating $\int_0^{x_k} \cL^j u \, dm = \int_0^{x_{k+1}} \cL^{j-1} u \, dm
    + \int_{1/2}^{y_k} \cL^{j-1} u \, dm$ and using that $u$ is supported on $Y$ yields
    \[
        \int_0^{x_k} \cL^j u \, dm
        = \sum_{r=0}^{j-1} \int_{1/2}^{y_{k+j-r-1}} \cL^r u \, dm
        \quad \text{for all } j \geq 0
        .
    \]
    Thus
    \[
        \int_0^{x_k} (\cL^{n+\ell} u - \cL^n u) \, dm
        = \sum_{r=n}^{n+\ell-1} \int_{1/2}^{y_{k+n+\ell-r-1}} \cL^r u \, dm
        - \sum_{r=0}^{n-1} \int_{y_{k+n+\ell-r-1}}^{y_{k+n-r-1}} \cL^r u \, dm
        .
    \]

    Since $1_Y = \cL^{N-1}(2^{N-1} 1_{Y_\delta})$,
    Lemma~\ref{lem:un} and bounded distortion give
    $c_0 S_\alpha(r + 1)^{-1} \lesssim \inf_Y \cL^r u \leq \sup_Y \cL^r u
    \lesssim C_0 S_\alpha(r + 1)^{-1}$.

    In the first sum, $y_{k + n + \ell - r - 1} - \frac{1}{2}
    \geq y_{2k} - \frac{1}{2} \asymp k^{-\alpha}$,
    so the terms are $\gtrsim c_0 S_\alpha(r+1)^{-1} k^{-\alpha}$,
    and the sum is $\gtrsim c_0 \ell S_\alpha(n + \ell)^{-1} k^{-\alpha}$.

    In the second sum, $y_{k + n - r - 1} - y_{k + n + \ell - r - 1}
    \leq \ell (y_k - y_{k + 1}) \asymp \ell k^{-\alpha - 1}$,
    so the terms are $\lesssim C_0 S_\alpha(r + 1)^{-1} \ell k^{-\alpha - 1}$.
    By Lemma~\ref{lem:sum_S},
    $\sum_{r=0}^{n-1} S_\alpha(r + 1)^{-1} \leq \sum_{r=1}^{n+\ell} S_\alpha(r)^{-1}
    \lesssim (n + \ell) S_\alpha(n + \ell)^{-1}$,
    hence the second sum is
    $\lesssim C_0 \ell k^{-\alpha - 1} (n + \ell) S_\alpha(n + \ell)^{-1}
    \leq C_0 M_0^{-1} \ell S_\alpha(n + \ell)^{-1} k^{-\alpha}$.

    Choosing $M_0 \geq 1$ sufficiently large completes the proof.
\end{proof}

\begin{proof}[Proof of Theorem~\ref{thm:sharp}]
    Set $\eta(x) = x$ on $[0, 1]$ and
    \[
        v = \eta 1_Y + \sum_{j=1}^\infty \cL^j (\eta 1_{(x_{j+1}, x_j]})
        .
    \]
    It is a direct verification that $v \in C^\infty(Y)$ with $v \geq 1/2$ on $Y$ and
    $\int_Y v \, dm = \int_0^1 \eta \, dm = 1/2$.
    To prove the theorem, it is enough to show that
    \begin{equation}
        \label{eq:Lveta}
        \|\cL^n (\cL v - \eta)\|_1 \gtrsim R_\alpha(n)
        .
    \end{equation}

    Denote $I_j = (x_{j+1}, x_j]$, $\eta_j = \eta 1_{I_j}$ and $w_j = \cL^j \eta_j$ for $j \geq 1$,
    so that $\eta = \eta 1_Y + \sum_{j=1}^\infty \eta_j$ and $v = \eta 1_Y + \sum_{j=1}^\infty w_j$.
    Observe that $\inf_Y w_j \asymp \sup_Y w_j \asymp j^{-1 - 2 \alpha}$.

    Let $M_0, c_1$ be as in Lemma~\ref{lem:delay_low} simultaneously for $v$
    and all $j^{1+2\alpha} w_j$.
    Fix $M \geq 2 M_0$ sufficiently large (as below), let $n \geq 1$, and set $A = (0, x_{Mn}]$.
    Note that $\cL^n \eta_j = \cL^{n-j} w_j$ for $1 \leq j \leq n$, while for $j > n$ we have
    $T^n(I_j) = I_{j-n}$ (which lies in $A$ if and only if $j \geq (M+1)n$).
    Using Lemma~\ref{lem:delay_low}, with some constant $C$,
    \begin{align*}
        \int_A \cL^n (v - \eta) \, dm
        & = \sum_{j=1}^n \int_A (\cL^n w_j - \cL^{n-j} w_j) \, dm
        + \sum_{j=n+1}^\infty \int_A \cL^n w_j \, dm
        - \int_0^{x_{(M+1)n}} x \, dx
        \\
        & \geq c_1 M^{-\alpha} \sum_{j=1}^n \frac{j^{-2\alpha}}{n^\alpha S_\alpha(n)}
        + 0 - \frac{1}{2} x_{(M+1)n}^2
        \geq c_1 M^{-\alpha} R_\alpha(n) - C M^{-2\alpha} R_\alpha(n)
        .
    \end{align*}
    Now, $\int_A \cL^n (\cL v - \eta) \, dm = \int_A \cL^n (\cL v - v) \, dm
    + \int_A \cL^n (v - \eta) \, dm$. Choosing $M$ large enough so that the first term is positive
    by Lemma~\ref{lem:delay_low}, and the right hand side above is $\gtrsim R_\alpha(n)$,
    we obtain~\eqref{eq:Lveta} and complete the proof.
\end{proof}

\appendix

\section{Useful things}

\begin{lemma}
    \label{lem:time}
    Let $\alpha, C > 0$ and $\theta \in (0, 1]$.
    Suppose that $\tau_1, \tau_2, \ldots$ are positive integer-valued random variables adapted to
    a filtration $(\cF_n)_{n \geq 0}$ with $\P(\tau_n = m \mid \cF_{n-1}) \leq C m^{-\alpha - 1}$
    for all $m,n \geq 1$, and that $s \geq 1$ is a stopping time with
    $\P(s = n \mid s \geq n , \; \cF_{n-1}) \geq \theta$ for all $n \geq 1$.
    Then
    \[
        \P(\tau_1 + \cdots + \tau_q = m \;\text{ for some }\; q \leq s)
        \leq A m^{-\alpha - 1}
        ,
    \]
    where $A$ depends continuously (only) on $\alpha$, $C$ and $\theta$.
\end{lemma}

\begin{proof}
    For $m \geq 1$, let $u(m)$ be the supremum of
    $\P(\tau_1 + \cdots + \tau_q = m \text{ for some } q \leq s)$
    over all processes satisfying our assumptions.
    If $\tau_1 + \cdots + \tau_q = m$ for some $q \leq s$, then either $\tau_1 = m$ and $q = 1$,
    or $\tau_1 < m$, $q,s \geq 2$, and $\tau_2 + \cdots + \tau_{1 + q'} = m - \tau_1$ with $q' \leq s - 1$.
    Then, conditioned on $\tau_1 = j$, $j < m$, and $s \geq 2$,
    \[
        \P(\tau_2 + \cdots + \tau_{1 + q'} = m - j \;\text{ for some }\; q' \leq s - 1)
        \leq u(m - j)
        .
    \]
    Therefore
    \[
        u(m) \leq C m^{-\alpha - 1} + \sum_{j=1}^{m-1} p_j \, u(m - j)
    \]
    for some $p_j \geq 0$ satisfying $p_j \leq C j^{-\alpha - 1}$ and
    $\sum_{j=1}^{m-1} p_j \leq 1 - \theta$.

    We prove $u(m) \leq A m^{-\alpha - 1}$ by induction on $m$ with a sufficiently
    large constant $A$.
    Assume that $u(k) \leq A k^{-\alpha - 1}$ for all $k < m$.
    First,
    \[
        \sum_{k=1}^{m-1} u(k)
        \leq \int_0^\infty \min(1, A x^{-\alpha - 1}) \, dx
        = \frac{\alpha + 1}{\alpha} A^{\frac{1}{\alpha + 1}}
        .
    \]
    Second, let $0 < \delta < 1$. For $j \leq \delta m$,
    \[
        u(m - j)
        \leq A (m - j)^{-\alpha - 1}
        \leq A (1 - \delta)^{-\alpha - 1} m^{-\alpha - 1}
        ,
    \]
    while for $j > \delta m$,
    \[
        p_j
        \leq C j^{-\alpha - 1}
        \leq C \delta^{-\alpha - 1} m^{-\alpha - 1}
        .
    \]
    Hence
    \begin{align*}
        u(m)
        & \leq C m^{-\alpha - 1}
        + \sum_{1 \leq j \leq \delta m} p_j u(m - j)
        + \sum_{\delta m < j < m} p_j u(m - j)
        \\
        & \leq  C m^{-\alpha - 1}
        + A (1 - \delta)^{-\alpha - 1} m^{-\alpha - 1} \sum_{1 \leq j \leq \delta m} p_j
        + C \delta^{-\alpha - 1} m^{-\alpha - 1} \sum_{\delta m < j < m} u(m - j)
        \\
        & \leq \Bigl(
            C
            + A (1 - \delta)^{-\alpha - 1} (1 - \theta)
            + C \delta^{-\alpha - 1} \frac{\alpha + 1}{\alpha} A^{\frac{1}{\alpha + 1}}
        \Bigr) m^{-\alpha - 1}
        .
    \end{align*}
    The above is $\leq A m^{-\alpha - 1}$ as long as $\delta$ is sufficiently small so that
    $(1 - \theta)(1 - \delta)^{-\alpha - 1} < 1$, and $A$ is sufficiently large.
    The choice of $\delta$ and $A$ completes the induction step and finishes the proof.
\end{proof}

\begin{lemma}
    \label{lem:sum_S}
    Let $\alpha > 0$ and $S_\alpha(n) = \sum_{j=1}^n j^{-\alpha}$ as in Section~\ref{sec:mem}.
    For all $n \geq 1$,
    \[
        \sum_{r=1}^n \frac{1}{S_\alpha(r)}
        \lesssim \frac{n}{S_\alpha(n)}
        .
    \]
\end{lemma}

\begin{proof}
    Note the inequality $S_\alpha(2j) \leq (1 + 2^{-\alpha}) S_\alpha(j)$ for $j \geq 1$.
    Choose $L \geq 1$ with $2^{L-1} \leq n < 2^L$.
    Splitting the sum into dyadic blocks $2^d \leq r < 2^{d+1}$, where $S_\alpha(r) \geq S_\alpha(2^d)$,
    we obtain
    \[
        \sum_{r=1}^n \frac{1}{S_\alpha(r)}
        \leq \sum_{d=0}^{L-1} \frac{2^d}{S_\alpha(2^d)}
        \leq \frac{2^L}{S_\alpha(2^L)} \sum_{d=0}^{L-1} \Bigl(\frac{1 + 2^{-\alpha}}{2}\Bigr)^{L - d}
        \lesssim \frac{2^L}{S_\alpha(2^L)}
        \leq \frac{2n}{S_\alpha(n)}
        .
        \qedhere
    \]
\end{proof}

\subsection*{AI use}

We used a mix of AI models from Google and Alibaba while working on this paper,
mostly to verify the arguments or to look for cleaner proofs.
The ideas are ours; this project long predates the rise of AI.
The text is written by humans.

\subsection*{Acknowledgements}

We are grateful to Great Bay University, in particular to Cece (Zhang Qian),
for warm hospitality and support, and to Caroline Wormell (University of Sydney)
and Yiwei Zhang (Anhui University of Science and Technology) for helpful discussions.
We are especially grateful to Roland Zweim\"uller (University of Vienna)
for the pointer to~\cite[Theorem~1.3.3]{A97}.


\begin{thebibliography}{KWW26}

\bibitem[A97]{A97} J.~Aaronson,
\emph{An Introduction to Infinite Ergodic Theory,}
Mathematical Surveys and Monographs, 50, American Mathematical Society, Providence, RI (1997).

\bibitem[AHNTV15]{AHNTV15} R.~Aimino, H.~Hu, M.~Nicol, A.~T\"or\"ok, S.~Vaienti,
\emph{Polynomial loss of memory for maps of the interval with a neutral fixed point,}
Discrete Contin. Dyn. Syst., 35 (2015), 793--806.

\bibitem[BGL18]{BGL18} C.~Bonanno, P.~Giulietti, M.~Lenci,
\emph{Infinite mixing for one-dimensional maps with an indifferent fixed point,}
Nonlinearity, 31 (2018), 5180--5213.

\bibitem[BL21]{BL21} C.~Bonanno, M.~Lenci,
\emph{Pomeau-Manneville maps are global-local mixing,}
Discrete Contin. Dyn. Syst., 41 (2021), 1051--1069.

\bibitem[CK25]{CK25} I.~Chevyrev, A.~Korepanov,
\emph{Rates of memory loss for null recurrent Markov chains,}
arXiv:2501.10169 (2025).

\bibitem[G04a]{G04a} S.~Gou\"ezel,
\emph{Sharp polynomial estimates for the decay of correlations,}
Israel J. Math., 139 (2004), 29--65.

\bibitem[G04b]{G04b} S.~Gou\"ezel,
\emph{Vitesse de d\'ecorr\'elation et th\'eor\`emes limites pour les applications non uniform\'ement dilatantes,}
Ph.D. thesis, \'Ecole Normale Sup\'erieure (2004).

\bibitem[G11]{G11} S.~Gou\"ezel,
\emph{Correlation asymptotics from large deviations in dynamical systems with infinite measure,}
Colloq. Math., 125 (2011), 193--212.

\bibitem[H04]{H04} H.~Hu,
\emph{Decay of correlations for piecewise smooth maps with indifferent fixed points,}
Ergodic Theory Dynam. Systems, 24 (2004), 495--524.

    \bibitem[K16]{K16} A.~Korepanov,
\emph{Linear response for intermittent maps with summable and nonsummable decay of correlations,}
Nonlinearity, 29 (2016), 1735--1754.

\bibitem[KL21]{KL21} A.~Korepanov, J.~Lepp\"anen,
\emph{Loss of memory and moment bounds for nonstationary intermittent dynamical systems,}
Comm. Math. Phys., 385 (2021), 905--935.

\bibitem[KWW26]{KWW26} A.~Korepanov, Y.~Wei, C.~Wormell,
\emph{Rigorous and effective numerics for Liverani-Saussol-Vaienti maps,}
arXiv:2610.01879 (2026).

\bibitem[L16]{L16} M.~Lenci,
\emph{A simple proof of the exactness of expanding maps of the interval with an indifferent fixed point,}
Chaos Solitons Fractals, 82 (2016), 148--154.

\bibitem[L71]{L71} M.~Lin,
\emph{Mixing for Markov operators,}
Z. Wahrsch. Verw. Gebiete, 19 (1971), 231--242.

\bibitem[LSV99]{LSV99} C.~Liverani, B.~Saussol, S.~Vaienti,
\emph{A probabilistic approach to intermittency,}
Ergodic Theory Dynam. Systems, 19 (1999), 671--685.

\bibitem[MT12]{MT12} I.~Melbourne, D.~Terhesiu,
\emph{Operator renewal theory and mixing rates for dynamical systems with infinite measure,}
Invent. Math., 189 (2012), 61--110.

\bibitem[PM80]{PM80} Y.~Pomeau, P.~Manneville,
\emph{Intermittent transition to turbulence in dissipative dynamical systems,}
Comm. Math. Phys., 74 (1980), 189--197.

\bibitem[S02]{S02} O.~Sarig,
\emph{Subexponential decay of correlations,}
Invent. Math., 150 (2002), 629--653.

\bibitem[T15]{T15} D.~Terhesiu,
\emph{Improved mixing rates for infinite measure-preserving systems,}
Ergodic Theory Dynam. Systems, 35 (2015), 585--614.

\bibitem[T16]{T16} D.~Terhesiu,
\emph{Mixing rates for intermittent maps of high exponent,}
Probab. Theory Related Fields, 166 (2016), 1025--1060.

\bibitem[T83]{T83} M.~Thaler,
\emph{Transformations on $[0,1]$ with infinite invariant measures,}
Israel J. Math., 46 (1983), 67--96.

\bibitem[T00]{T00} M.~Thaler,
\emph{The asymptotics of the Perron-Frobenius operator of a class of interval maps preserving infinite measures,}
Studia Math., 143 (2000), 103--119.

\bibitem[Y98]{Y98} L.-S.~Young,
\emph{Statistical properties of dynamical systems with some hyperbolicity,}
Ann. of Math., 147 (1998), 585--650.

\bibitem[Y99]{Y99} L.-S.~Young,
\emph{Recurrence times and rates of mixing,}
Israel J. Math., 110 (1999), 153--188.

\end{thebibliography}
\end{document}